\documentclass[11pt,a4paper,reqno]{article}
\usepackage[T1]{fontenc}
\usepackage{lmodern}
\usepackage{amsmath,amssymb,amsthm}
\usepackage[a4paper,left=30mm,right=30mm,top=28mm,bottom=28mm,headheight=14pt,headsep=16pt]{geometry}
\usepackage{microtype,booktabs,tikz}
\usepackage[font=small,labelfont=bf,labelsep=quad]{caption}
\usepackage[hidelinks,pdfencoding=auto]{hyperref}
\hypersetup{pdftitle={Exact Mode-Locking Intervals for a Family of Piecewise-Linear Circle Homeomorphisms},
  pdfauthor={J. J. Karimov and F. A. Ibragimova},
  pdfkeywords={circle homeomorphisms, rotation number, mode locking, break points, Devil's staircase}}
\numberwithin{equation}{section}
\newtheorem{mainthm}{Theorem}

\newtheorem{lemma}{Lemma}[section]
\newtheorem{proposition}[lemma]{Proposition}
\newcommand{\R}{\mathbb R}
\newcommand{\Z}{\mathbb Z}
\newcommand{\T}{\mathbb T}
\newcommand{\doi}[1]{\href{https://doi.org/#1}{\mbox{https://doi.org/#1}}}
\begin{document}
\thispagestyle{plain}
\begin{center}
{\LARGE\bfseries Exact Mode-Locking Intervals in \\[4pt]
a Piecewise-Linear Circle Homeomorphisms\par}
\vspace{14pt}
{\large J. J. Karimov \quad and \quad F. A. Ibragimova\par}
\vspace{5pt}
Turin Polytechnic University in Tashkent, Tashkent, Uzbekistan\\[3pt]
{\small Corresponding author J. J. Karimov \quad
\href{mailto:j.karimov@polito.uz}{\texttt{j.karimov@polito.uz}}\\
ORCID \href{https://orcid.org/0000-0002-5075-5060}{0000-0002-5075-5060}}
\end{center}
\begin{abstract}
We determine the mode-locking intervals of a family of circle
homeomorphisms obtained by translating a piecewise-linear lift with
slopes $a$ and $1/a$, where $a>1$. For a reduced rotation number $p/q$,
the lower endpoint is the parameter at which the interior break point
is periodic, and the upper endpoint is determined by the orbit of the
origin. The cyclic order of each orbit fixes its branch itinerary.
Thus each endpoint can be computed by composing $q$ affine functions.
The interval has positive length precisely when $q$ is odd. For slopes
$2$ and $1/2$, the intervals at $1/3$ and $2/5$ are $[1/6,1/5]$ and
$[5/21,1/4]$, respectively. We prove that the interiors of the locking
intervals have full Lebesgue measure in every parameter period for
each fixed $a>1$. The proof uses a change of scale under which an
orbit gains two iterates for each complete turn. This relation gives a
nested family of parameter intervals with uniformly bounded distortion
and proves completeness of the Devil's staircase.
\end{abstract}

\noindent\textbf{Keywords}\quad Circle homeomorphism, rotation number, mode locking,
piecewise-linear map, break point, Devil's staircase

\smallskip
\noindent\textbf{Mathematics Subject Classification (2020)}\quad 37E10, 37C25, 37B10

\section{Introduction}\label{sec:intro}
In the family below, take the two slopes to be $2$ and $1/2$.
At translation $1/6$ the orbit of the break point $1/3$ makes one
turn in three steps. At translation $1/5$ the orbit of $0$ does the
same. Monotonicity pins the rotation number at $1/3$ between these
parameters. Why should the plateau end exactly at these two values?
And how much of a parameter period do all the plateaus cover?

Fix $a>1$, put $L=a+1$ and $c=1/L$, and consider the lift
\begin{equation}\label{eq:lift}
 H_\mu(x)=\mu+h_a(x),\qquad
 h_a(x)=
 \begin{cases}
 ax,&0\le x\le c,\\[2pt]
 1+(x-1)/a,&c\le x\le1,
 \end{cases}
 \qquad h_a(x+1)=h_a(x)+1 .
\end{equation}
The two expressions agree at $c$. The induced map of
$\T=\R/\Z$ is an orientation-preserving homeomorphism with two
break points. The ratio of the right derivative to the left derivative
is $a^2$ at $0$ and $a^{-2}$ at $c$. These opposite jumps will
distinguish the two ends of every nondegenerate plateau.

We keep track of the lift by using the real translation number
\[
 \tau_a(\mu)=\lim_{n\to\infty}\frac{H_\mu^n(x)-x}{n}.
\]
Its residue modulo one is the circle rotation number. For $r\in\R$
write $I_r=\{\mu:\tau_a(\mu)=r\}$ and $\ell_r=|I_r|$, suppressing
the dependence on $a$. The function $\tau_a$ is continuous and
nondecreasing, and $I_{r+1}=I_r+1$. We call $I_r$ a locking interval
when $\ell_r>0$.

\begin{mainthm}[Exact endpoints]\label{thm:endpoints}
Let $p/q$ be reduced, with $q\ge1$. Then
$I_{p/q}=[\mu^-_{p/q},\mu^+_{p/q}]$, where the endpoints are the
unique solutions of the respective equations
\begin{equation}\label{eq:mainroots}
 H_{\mu^-_{p/q}}^q(c)=c+p,\qquad H_{\mu^+_{p/q}}^q(0)=p .
\end{equation}
The inequality $\mu^-_{p/q}<\mu^+_{p/q}$ holds precisely when $q$ is odd. If $q$ is
even, their common value $\mu$ satisfies $H_\mu^q(x)=x+p$ for all $x$.
The recursion in Proposition~\ref{prop:word} computes each solution
in $q$ affine steps from $a,p,q$.
\end{mainthm}

For example, when $a=2$ the levels $1/3$, $1/2$ and $2/5$ give
\[
 I_{1/3}=[1/6,1/5],\qquad I_{1/2}=\{1/3\},\qquad
 I_{2/5}=[5/21,1/4].
\]
Both even and odd denominators occur in every open interval of levels. Counting the levels
alone therefore tells us little about the total length of the
locking intervals.

\begin{mainthm}[Completeness]\label{thm:complete}
For every fixed $a>1$, the union of the interiors of the rational
locking intervals has full Lebesgue measure in $\R$. Equivalently,
\begin{equation}\label{eq:series}
 \sum_{\substack{q\ge1\\q\ {\rm odd}}}
 \ \sum_{\substack{0\le p<q\\ \gcd(p,q)=1}}\ell_{p/q}=1 .
\end{equation}
Every irrational level consists of a single parameter.
\end{mainthm}

We use \emph{complete Devil's staircase} in this measure-theoretic
sense. The classical numerical study of Jensen, Bak and Bohr
\cite{JBB} concerned the critical sine circle map. In \eqref{eq:lift}
both slopes remain strictly positive. In particular, the question of
completeness arises here within a family of homeomorphisms.

\subsection*{Relation to earlier work}
Two-piece affine circle homeomorphisms occur in Herman's work
\cite{Herman} and in the study of tip maps by Campbell, Galeeva,
Tresser and Uherka \cite{CGTU}. In the notation of \cite{CGTU},
take the length of the contracting arc to be $\delta=a/L$ and the
expanding slope to be $S=a$. The other slope is then
$(1-S(1-\delta))/\delta=1/a$. Moving the origin to the start of
the expanding arc gives $\mu=\Omega-(a-1)/(2L)$, where $\Omega$ is
their translation parameter. Thus $1<S<1/(1-\delta)$.

Campbell et al.\ \cite[\S7 and Appendix~D]{CGTU} asked whether the
rational intervals exhaust a horizontal slice below the critical line.
Their numerical evidence suggested a positive measure of irrational
parameters. Theorem~\ref{thm:complete} gives zero measure on every
slice specified above. Ghazouani \cite{Ghazouani} proved almost-everywhere
Morse--Smale behaviour in the space of two-piece affine circle
homeomorphisms. A prescribed one-dimensional slice can lie in an
exceptional set for an ambient measure. The argument here works with
the translation parameter alone and keeps the slopes fixed throughout.

The collapse of a rational interval to a point is usually called
\emph{pinching}. It has been studied for piecewise-linear maps in
\cite{CGTU,Boyland,GMM}. We give a direct proof of the parity rule
for reciprocal slopes because the same visit counts determine which
affine branch to use at each step of the endpoint calculation.

The denominators of continued fraction convergents index dynamical
partitions and return times for irrational circle homeomorphisms
\cite{K22,K24}. Here each convergent $p/q$ specifies a parameter
interval. Section~\ref{sec:conv} illustrates the link for $\sqrt{2}-1$.
The measure under study also changes. The singularity exponents
in \cite{DK} describe the invariant measure on the phase circle of
a map with one break. The lengths in \eqref{eq:series} refer to the
translation axis of a map with two breaks.

\section{The two periodic break points}\label{sec:periodic}

\subsection{Translation numbers and extremal displacements}
We recall the lift argument for the rotation number
\cite{Herman,KH}. For an increasing degree-one lift $H$, let $m_n$
and $M_n$ be the minimum and maximum of $H^n(x)-x$ on $[0,1]$.
Monotonicity and $H^n(x+1)=H^n(x)+1$ give $M_n-m_n\le1$.
The sequence $(m_n)$ is superadditive and $(M_n)$ is subadditive.
Hence $m_n/n$ and $M_n/n$ converge to the same limit $\tau(H)$,
and
\[
 \left|\frac{H^n(x)-x}{n}-\tau(H)\right|\le \frac1n .
\]
This uniform estimate gives continuity of $\tau_a$ in $\mu$.
Pointwise order of increasing lifts is preserved by iteration,
so $\tau_a$ is nondecreasing. The degree-one relation yields
$\tau_a(\mu+1)=\tau_a(\mu)+1$. In particular, each level is a
nonempty compact interval, possibly a point.

Fix a reduced $p/q$ and set
\begin{equation}\label{eq:displacement}
 G_\mu(x)=H_\mu^q(x)-x-p,\qquad
 U(\mu)=\max_{[0,1]}G_\mu,\qquad V(\mu)=\min_{[0,1]}G_\mu .
\end{equation}
A zero of $G_\mu$ gives a periodic orbit with translation number $p/q$.
If there is no zero, the lift $H_\mu^q-p$ moves every point by at least
a fixed positive distance in one direction, and its translation number
$q\tau_a(\mu)-p$ is nonzero. Consequently
\[
 \mu\in I_{p/q}\quad\Longleftrightarrow\quad
 V(\mu)\le0\le U(\mu).
\]
For $\nu>\mu$, induction gives
$H_\nu^j(x)\ge H_\mu^j(x)+\nu-\mu$ for every $j\ge1$.
Thus $U$ and $V$ are continuous, strictly increasing and unbounded
in both directions. Writing $\alpha=\min I_{p/q}$ and
$\beta=\max I_{p/q}$, we obtain
\begin{equation}\label{eq:extrema}
 U(\alpha)=0,\qquad V(\beta)=0 .
\end{equation}
In particular, $\alpha=\beta$ if and only if $G_\alpha$ vanishes
identically.

\begin{lemma}\label{lem:break}
At $\alpha$ the break $c$ is periodic, and at $\beta$ the break $0$
is periodic. Each equation in \eqref{eq:mainroots} has only one
solution.
\end{lemma}
\begin{proof}
For fixed $b\in\{0,c\}$ the function $\mu\mapsto G_\mu(b)$ is
continuous and increases by at least $\nu-\mu$ from $\mu$ to $\nu$.
It therefore has exactly one zero. If $\alpha=\beta$ both equations
hold by \eqref{eq:extrema}.

Suppose $\alpha<\beta$. Cut the circle at all preimages of $0$ and
$c$ of orders $0,\ldots,q-1$. On each closed arc so obtained,
$G_\mu$ is affine. At $\alpha$ its maximum is attained at a cut,
even when a whole arc is maximising. At $\beta$ the same holds
for its minimum. If $G_\mu(x)=0$ at a cut and
$H_\mu^j(x)=b+k$ with $k\in\Z$, then
\[
 H_\mu^q(b+k)=H_\mu^j(x+p)=b+k+p .
\]
Hence at least one break is periodic at each endpoint. Since a
given break can solve its equation only once, exactly one is
periodic at each endpoint.

A periodic orbit at level $p/q$ has least period $q$ on the circle,
by coprimality. At its periodic break $b$, only the first factor in
the one-sided chain rule for $H_\mu^q$ has a derivative jump.
At $\alpha$ the point $b$ is a maximum of $G_\alpha$. Thus
$D_-H_\alpha^q(b)\ge1\ge D_+H_\alpha^q(b)$, where $D_-$ and $D_+$
denote the left and right derivatives. Only $c$ has a downward jump.
The minimum at $\beta$ requires the upward jump at $0$.
\end{proof}

\subsection{The parity of the denominator}
For two-break maps with irrational rotation number, Dzhalilov, Jalilov
and Mayer \cite{DJM} studied the derivatives of iterates at return
times on the corresponding partition arcs. At a rational level we need
only the product of slopes over one period.
On an orbit segment $x,H_\mu(x),\ldots,H_\mu^{q-1}(x)$ avoiding
both breaks modulo one, let $m$ count the visits to $(0,c)$ modulo
one. Then
\begin{equation}\label{eq:mult}
 (H_\mu^q)'(x)=a^m a^{-(q-m)}=a^{2m-q}.
\end{equation}
If $\alpha=\beta$, the return map is the translation by $p$.
Choosing $x$ outside the finite cut set in Lemma~\ref{lem:break}
shows that $2m=q$. Thus odd denominators always give a plateau.

For the converse we will use the cyclic ordering of a periodic orbit.
Write its representatives as
$0\le z_0<z_1<\cdots<z_{q-1}<1$ and extend them by
$z_{i+q}=z_i+1$ for $i\in\Z$. The lift acts on this ordered set by
an increasing bijection of the indices, hence by a shift $i\mapsto i+d$.
After $q$ steps the displacement is $d$, so $d=p$. Thus
\begin{equation}\label{eq:order}
 H_\mu(z_i)=z_{i+p}\qquad (i\in\Z).
\end{equation}

\begin{lemma}\label{lem:parity}
If $\alpha<\beta$, then $q$ is odd.
\end{lemma}
\begin{proof}
Take $\alpha<\mu<\beta$. Equations \eqref{eq:extrema} give
$V(\mu)<0<U(\mu)$. Neither break is periodic by Lemma~\ref{lem:break},
so no zero of $G_\mu$ is a cut. An affine piece containing an
interval of zeros would also vanish at its endpoints. All zeros are
therefore isolated crossings. Periodicity of $G_\mu$ gives a downward
crossing and an upward crossing.

The multipliers at these crossings are respectively less than and
greater than one. They lie on distinct periodic orbits since the
product in \eqref{eq:mult} is constant along an orbit. Denote their
visit counts by $m_-$ and $m_+$. Then
\[
 m_-<q/2<m_+ .
\]
By \eqref{eq:order}, the $q$ gaps between consecutive points of the
first orbit are permuted transitively. The second orbit has exactly
one point in each gap. The orbits thus alternate around the circle,
and their counts in $(0,c)$ differ by at most one. The strict
inequalities are possible only for odd $q$.
\end{proof}

This proves the endpoint and parity assertions of
Theorem~\ref{thm:endpoints}. For even $q$ the lift identity also gives
a direct conjugacy to the rotation by $p/q$. Indeed,
\[
 K(x)=\frac1q\sum_{j=0}^{q-1}\left(H_\mu^j(x)-\frac{jp}{q}\right)
\]
is an increasing degree-one homeomorphism and
$K(H_\mu(x))-K(x)=(H_\mu^q(x)-x)/q=p/q$.

\section{Computing both endpoints from the cyclic order}\label{sec:algorithm}
For a fixed itinerary the return equation is affine. The usual
difficulty is deciding which itineraries to test. At the endpoints
the periodic break provides a starting point, and the multiplier
determines how many orbit points lie on either side of $c$.
This leaves one itinerary for each endpoint, with a harmless choice
of branch at a break.

\begin{proposition}[Affine recursion]\label{prop:word}
Let $0\le p<q$ and $\gcd(p,q)=1$. Put $m=\lceil q/2\rceil$ and
define the coefficients for ranks $0\le i<q$ by
\[
 (s_i,d_i)=
 \begin{cases}
 (a,0),&0\le i<m,\\
 (1/a,1-1/a),&m\le i<q .
 \end{cases}
\]
For the lower endpoint take $(b,i_0)=(c,\lfloor q/2\rfloor)$.
For the upper endpoint take $(b,i_0)=(0,0)$. Starting with
$A_0=b$, $B_0=0$, compute for $0\le j<q$
\begin{equation}\label{eq:rec}
 \begin{aligned}
 e_j&=\left\lfloor (i_j+p)/q\right\rfloor,&
 i_{j+1}&=i_j+p-qe_j,\\
 A_{j+1}&=s_{i_j}A_j+d_{i_j}-e_j,&
 B_{j+1}&=s_{i_j}B_j+1 .
 \end{aligned}
\end{equation}
The chosen endpoint is
\begin{equation}\label{eq:answer}
 \mu=\frac{b-A_q}{B_q}.
\end{equation}
All other levels follow by integer translation of the parameter.
\end{proposition}
\begin{proof}
Consider first an odd denominator. At the upper endpoint the orbit
of $0$ avoids $c$. Let $k$ be its number of representatives in
$[0,c)$. A small perturbation of $0$ to the right counts $k$
expanding steps. A perturbation to the left counts $k-1$. Since
$G_\beta$ has a minimum at $0$, the corresponding derivatives satisfy
\[
 a^{2(k-1)-q}\le1\le a^{2k-q}.
\]
Both exponents are odd, so $k=(q+1)/2$. At the lower endpoint
count instead the $k$ representatives in $(0,c]$ on the orbit of $c$.
A perturbation to the left counts $k$ expanding steps, one to the
right counts $k-1$, and the maximum of $G_\alpha$ gives the same
inequalities. Thus $c$ has rank $k-1=\lfloor q/2\rfloor$.
We use the expanding formula at $c$ in this case.

If $q$ is even, the return map is a translation. The orbit of $0$
must contain $c$, since otherwise the jump at $0$ would survive
in the derivative of $H_\mu^q$. A small perturbation to the right
of $0$ follows the right sides of both breaks. Its multiplier is one,
so precisely $q/2$ orbit representatives lie in $[0,c)$. The rank
of $c$ is now $q/2$, and the contracting formula applies there.
The formulas in \eqref{eq:lift} agree at $c$ in either case.

These counts give exactly the indicated coefficients in rank order.
By \eqref{eq:order}, passing to representatives in $[0,1)$ gives
$z_{i_{j+1}}=s_{i_j}z_{i_j}+d_{i_j}+\mu-e_j$. Induction yields
$z_{i_j}=A_j+B_j\mu$. At step $q$ the initial rank returns, so
$A_q+B_q\mu=b$. All slopes are positive, hence $B_q>0$.
\end{proof}

\subsection{Two locking intervals}\label{sec:examples}
For $p/q=2/5$, the lower endpoint starts at rank $2$. Adding
$2$ modulo $5$ gives the successive ranks $2,4,1,3,0$. The orbit
crosses the end of the unit interval on leaving ranks $4$ and $3$.
At the upper endpoint the same cyclic order starts at rank $0$.
Table~\ref{tab:words} records the data needed in \eqref{eq:answer}
for this level and for $1/3$.

\begin{table}[htb]
\centering
\caption{The two choices of periodic break in \eqref{eq:rec}. The ranks
are listed before the return to $i_0$.}\label{tab:words}
\begin{tabular}{ccccc}
\toprule
$p/q$ & $b$ & $i_0,\ldots,i_{q-1}$ & $b-A_q$ & $B_q$\\
\midrule
$1/3$ & $c$ & $1,2,0$ & $2/(a+1)$ & $a+2$\\
      & $0$ & $0,1,2$ & $1/a$ & $(2a+1)/a$\\[2pt]
$2/5$ & $c$ & $2,4,1,3,0$ & $(a+3)/(a+1)$ & $2a+3$\\
      & $0$ & $0,2,4,1,3$ & $2/a$ & $(3a+2)/a$\\
\bottomrule
\end{tabular}
\end{table}

Dividing the last two entries of each row gives
\begin{equation}\label{eq:examples}
 \begin{aligned}
 I_{1/3}&=\left[\frac{2}{(a+1)(a+2)},\frac{1}{2a+1}\right],\\[3pt]
 I_{2/5}&=\left[\frac{a+3}{(a+1)(2a+3)},\frac{2}{3a+2}\right].
 \end{aligned}
\end{equation}
For $a=2$ one can check all four endpoints directly on the lift,
without reducing the iterates modulo one. At the ends of $I_{1/3}$
the orbits are
\[
 \begin{aligned}
 \mu=1/6:\quad &\tfrac13\longmapsto\tfrac56
       \longmapsto\tfrac{13}{12}\longmapsto\tfrac43,\\
 \mu=1/5:\quad &0\longmapsto\tfrac15\longmapsto\tfrac35\longmapsto1 .
 \end{aligned}
\]
At the ends of $I_{2/5}$ they are
\[
 \begin{aligned}
 \mu=5/21:\quad &\tfrac13\longmapsto\tfrac{19}{21}\longmapsto
 \tfrac{25}{21}\longmapsto\tfrac{34}{21}\longmapsto
 \tfrac{43}{21}\longmapsto\tfrac73,\\
 \mu=1/4:\quad &0\longmapsto\tfrac14\longmapsto\tfrac34
 \longmapsto\tfrac98\longmapsto\tfrac32\longmapsto2 .
 \end{aligned}
\]
Monotonicity gives constancy between the two parameters in each pair.
Lemma~\ref{lem:break} gives maximality. The widths are $1/30$ and
$1/84$, respectively.

\subsection{A sequence of rational approximations}\label{sec:conv}
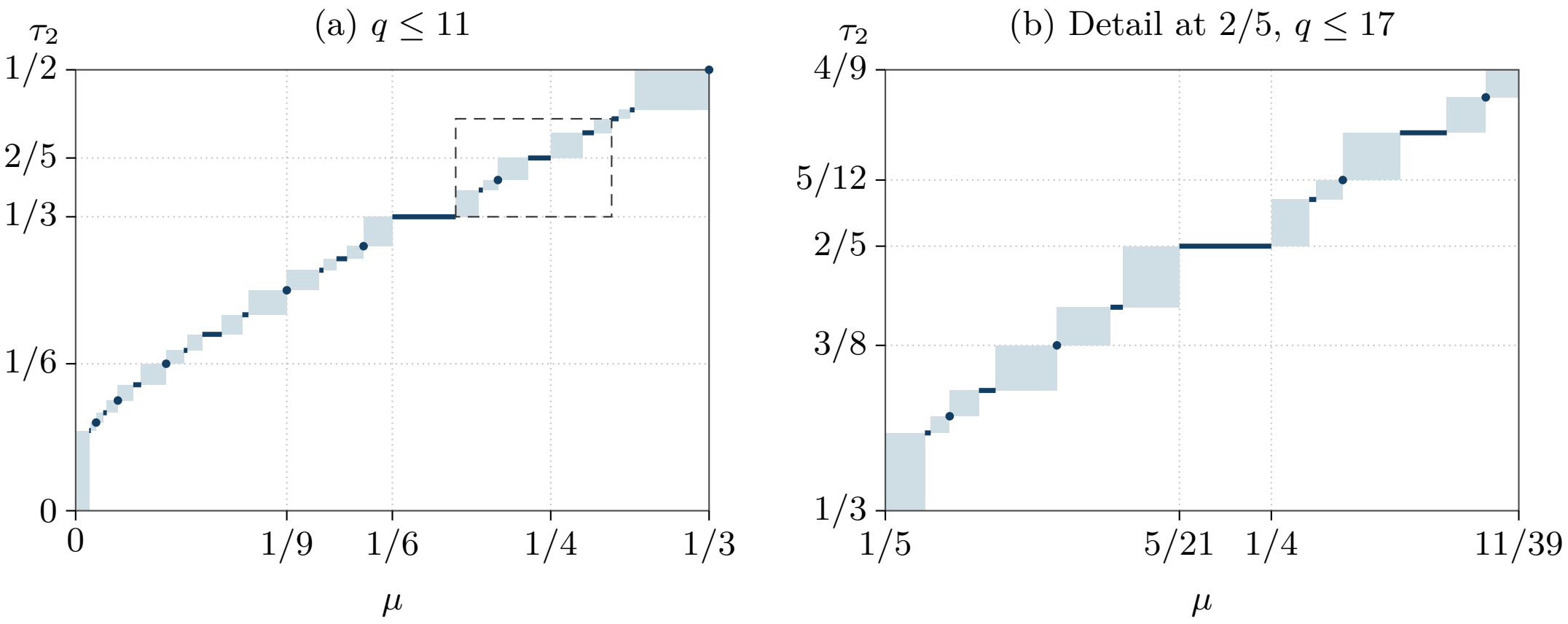
\begin{figure}[htb]
\centering
\begin{tikzpicture}[font=\footnotesize,line cap=butt]
\definecolor{plateau}{RGB}{19,61,97}
\definecolor{bounds}{RGB}{207,221,229}
\tikzset{gridline/.style={black!22,thin,densely dotted},
  level/.style={plateau,line width=1.3pt}}

\begin{scope}[xshift=0cm,x=5.75cm,y=4.0cm]
\node[anchor=south] at (0.5,1.025) {(a) $q\le 11$};
\draw[gridline] ({1/3},0) -- ({1/3},1);
\draw[gridline] ({1/2},0) -- ({1/2},1);
\draw[gridline] ({3/4},0) -- ({3/4},1);
\draw[gridline] (0,{1/3}) -- (1,{1/3});
\draw[gridline] (0,{2/3}) -- (1,{2/3});
\draw[gridline] (0,{4/5}) -- (1,{4/5});
\fill[bounds] ({0},{0}) rectangle ({1/47},{2/11});
\fill[bounds] ({3/125},{2/11}) rectangle ({1/31},{1/5});
\fill[bounds] ({1/31},{1/5}) rectangle ({1/23},{2/9});
\fill[bounds] ({3/61},{2/9}) rectangle ({1/15},{1/4});
\fill[bounds] ({1/15},{1/4}) rectangle ({1/11},{2/7});
\fill[bounds] ({3/29},{2/7}) rectangle ({1/7},{1/3});
\fill[bounds] ({1/7},{1/3}) rectangle ({7/41},{4/11});
\fill[bounds] ({3/17},{4/11}) rectangle ({1/5},{2/5});
\fill[bounds] ({3/13},{2/5}) rectangle ({5/19},{4/9});
\fill[bounds] ({3/11},{4/9}) rectangle ({1/3},{1/2});
\fill[bounds] ({1/3},{1/2}) rectangle ({5/13},{6/11});
\fill[bounds] ({9/23},{6/11}) rectangle ({7/17},{4/7});
\fill[bounds] ({3/7},{4/7}) rectangle ({5/11},{3/5});
\fill[bounds] ({5/11},{3/5}) rectangle ({1/2},{2/3});
\fill[bounds] ({3/5},{2/3}) rectangle ({7/11},{8/11});
\fill[bounds] ({9/14},{8/11}) rectangle ({2/3},{3/4});
\fill[bounds] ({2/3},{3/4}) rectangle ({5/7},{4/5});
\fill[bounds] ({3/4},{4/5}) rectangle ({4/5},{6/7});
\fill[bounds] ({9/11},{6/7}) rectangle ({11/13},{8/9});
\fill[bounds] ({6/7},{8/9}) rectangle ({7/8},{10/11});
\fill[bounds] ({15/17},{10/11}) rectangle ({1},{1});
\draw[black!70,thin] (0,0) rectangle (1,1);
\draw[level] ({1/47},{2/11}) -- ({3/125},{2/11});
\fill[plateau] ({1/31},{1/5}) circle[radius=1.1pt];
\draw[level] ({1/23},{2/9}) -- ({3/61},{2/9});
\fill[plateau] ({1/15},{1/4}) circle[radius=1.1pt];
\draw[level] ({1/11},{2/7}) -- ({3/29},{2/7});
\fill[plateau] ({1/7},{1/3}) circle[radius=1.1pt];
\draw[level] ({7/41},{4/11}) -- ({3/17},{4/11});
\draw[level] ({1/5},{2/5}) -- ({3/13},{2/5});
\draw[level] ({5/19},{4/9}) -- ({3/11},{4/9});
\fill[plateau] ({1/3},{1/2}) circle[radius=1.1pt];
\draw[level] ({5/13},{6/11}) -- ({9/23},{6/11});
\draw[level] ({7/17},{4/7}) -- ({3/7},{4/7});
\fill[plateau] ({5/11},{3/5}) circle[radius=1.1pt];
\draw[level] ({1/2},{2/3}) -- ({3/5},{2/3});
\draw[level] ({7/11},{8/11}) -- ({9/14},{8/11});
\fill[plateau] ({2/3},{3/4}) circle[radius=1.1pt];
\draw[level] ({5/7},{4/5}) -- ({3/4},{4/5});
\draw[level] ({4/5},{6/7}) -- ({9/11},{6/7});
\draw[level] ({11/13},{8/9}) -- ({6/7},{8/9});
\draw[level] ({7/8},{10/11}) -- ({15/17},{10/11});
\fill[plateau] ({1},{1}) circle[radius=1.1pt];
\draw[black!80,densely dashed] ({3/5},{2/3}) rectangle ({11/13},{8/9});
\draw ({0},0) -- ++(0,-2.5pt) node[below,inner sep=2pt] {$0$};
\draw ({1/3},0) -- ++(0,-2.5pt) node[below,inner sep=2pt] {$1/9$};
\draw ({1/2},0) -- ++(0,-2.5pt) node[below,inner sep=2pt] {$1/6$};
\draw ({3/4},0) -- ++(0,-2.5pt) node[below,inner sep=2pt] {$1/4$};
\draw ({1},0) -- ++(0,-2.5pt) node[below,inner sep=2pt] {$1/3$};
\draw (0,{0}) -- ++(-2.5pt,0) node[left,inner sep=2pt] {$0$};
\draw (0,{1/3}) -- ++(-2.5pt,0) node[left,inner sep=2pt] {$1/6$};
\draw (0,{2/3}) -- ++(-2.5pt,0) node[left,inner sep=2pt] {$1/3$};
\draw (0,{4/5}) -- ++(-2.5pt,0) node[left,inner sep=2pt] {$2/5$};
\draw (0,{1}) -- ++(-2.5pt,0) node[left,inner sep=2pt] {$1/2$};
\node at (0.5,-0.215) {$\mu$};
\node[anchor=south east] at (0,1.025) {$\tau_2$};
\end{scope}
\begin{scope}[xshift=7.35cm,x=5.75cm,y=4.0cm]
\node[anchor=south] at (0.5,1.025) {(b) Detail at $2/5$, $q\le 17$};
\draw[gridline] ({13/28},0) -- ({13/28},1);
\draw[gridline] ({39/64},0) -- ({39/64},1);
\draw[gridline] (0,{3/8}) -- (1,{3/8});
\draw[gridline] (0,{3/5}) -- (1,{3/5});
\draw[gridline] (0,{3/4}) -- (1,{3/4});
\fill[bounds] ({0},{0}) rectangle ({1/16},{3/17});
\fill[bounds] ({39/544},{3/17}) rectangle ({13/128},{3/14});
\fill[bounds] ({13/128},{3/14}) rectangle ({13/88},{3/11});
\fill[bounds] ({39/224},{3/11}) rectangle ({13/48},{3/8});
\fill[bounds] ({13/48},{3/8}) rectangle ({91/256},{6/13});
\fill[bounds] ({3/8},{6/13}) rectangle ({13/28},{3/5});
\fill[bounds] ({39/64},{3/5}) rectangle ({91/136},{12/17});
\fill[bounds] ({117/172},{12/17}) rectangle ({13/18},{3/4});
\fill[bounds] ({13/18},{3/4}) rectangle ({13/16},{6/7});
\fill[bounds] ({39/44},{6/7}) rectangle ({91/96},{15/16});
\fill[bounds] ({91/96},{15/16}) rectangle ({1},{1});
\draw[black!70,thin] (0,0) rectangle (1,1);
\draw[level] ({1/16},{3/17}) -- ({39/544},{3/17});
\fill[plateau] ({13/128},{3/14}) circle[radius=1.1pt];
\draw[level] ({13/88},{3/11}) -- ({39/224},{3/11});
\fill[plateau] ({13/48},{3/8}) circle[radius=1.1pt];
\draw[level] ({91/256},{6/13}) -- ({3/8},{6/13});
\draw[level] ({13/28},{3/5}) -- ({39/64},{3/5});
\draw[level] ({91/136},{12/17}) -- ({117/172},{12/17});
\fill[plateau] ({13/18},{3/4}) circle[radius=1.1pt];
\draw[level] ({13/16},{6/7}) -- ({39/44},{6/7});
\fill[plateau] ({91/96},{15/16}) circle[radius=1.1pt];
\draw ({0},0) -- ++(0,-2.5pt) node[below,inner sep=2pt] {$1/5$};
\draw ({13/28},0) -- ++(0,-2.5pt) node[below,inner sep=2pt] {$5/21$};
\draw ({39/64},0) -- ++(0,-2.5pt) node[below,inner sep=2pt] {$1/4$};
\draw ({1},0) -- ++(0,-2.5pt) node[below,inner sep=2pt] {$11/39$};
\draw (0,{0}) -- ++(-2.5pt,0) node[left,inner sep=2pt] {$1/3$};
\draw (0,{3/8}) -- ++(-2.5pt,0) node[left,inner sep=2pt] {$3/8$};
\draw (0,{3/5}) -- ++(-2.5pt,0) node[left,inner sep=2pt] {$2/5$};
\draw (0,{3/4}) -- ++(-2.5pt,0) node[left,inner sep=2pt] {$5/12$};
\draw (0,{1}) -- ++(-2.5pt,0) node[left,inner sep=2pt] {$4/9$};
\node at (0.5,-0.215) {$\mu$};
\node[anchor=south east] at (0,1.025) {$\tau_2$};
\end{scope}
\end{tikzpicture}
\caption{Rational levels for $a=2$. Segments show exact locking
intervals and dots mark singleton levels. Between consecutive listed
levels the graph lies in the shaded rectangle by monotonicity.
Panel (b) enlarges the dashed box and includes higher denominators.}
\label{fig:stair}
\end{figure}

Karimov used symbolic sequences \cite{K23} and generalized dynamical
partitions \cite{K24} to study one-break maps with rotation numbers
$\rho_k=(\sqrt{k^2+4}-k)/2=[0;\overline{k}]$ for positive integers $k$.
The denominators of their convergents satisfy
$q_0=1$, $q_1=k$ and $q_{n+1}=kq_n+q_{n-1}$.
For $k=2$ the denominators alternate in parity. With $a=2$ the first
four convergents after $0/1$ give
\[
 \begin{array}{c|cccc}
 p/q & 1/2 & 2/5 & 5/12 & 12/29\\ \hline
 I_{p/q} & \{1/3\} & [5/21,1/4] & \{7/27\} & [47/183,9/35] .
 \end{array}
\]
Thus the same integers that index successive returns in a dynamical
partition distinguish single parameters from intervals of locking
in this example. Figure~\ref{fig:stair} shows the levels near $2/5$.

\section{Completeness of the Devil's staircase}\label{sec:complete}

Theorem~\ref{thm:endpoints} decides which rationals have positive
width. To add these widths over all denominators we use a different
description of the same family. We compare orbits at two parameters.
The resulting identity lets us remove a definite proportion of
each interval at every step.

\subsection{A change of scale}
Use $u=Lx$ and $t=L\mu$, so that the break $c$ moves to $1$ on a
circle of circumference $L=a+1$. The scaled lift is
\begin{equation}\label{eq:scaled}
 f_t(u)=L H_{t/L}(u/L)=t+
 \begin{cases}
 au,&0\le u\le1,\\
 a+(u-1)/a,&1\le u\le L,
 \end{cases}
 \qquad f_t(u+L)=f_t(u)+L .
\end{equation}
Write $R(t)=\tau_a(t/L)$, measured in turns. Thus
$R(t)=\lim_{j\to\infty}(f_t^j(u)-u)/(jL)$ and $R(t+L)=R(t)+1$.
Since $f_0(u)-u$ ranges from $0$ to $a-1$, the fixed point criterion
gives
\begin{equation}\label{eq:integer}
 R^{-1}(0)=[1-a,0],\qquad R^{-1}(1)=[2,L].
\end{equation}
It remains to study $0\le t\le2$.

There is a useful symmetry about $t=1$. Write $T_v(u)=u+v$ and
$J=f_1$. The map $J$ exchanges the two arcs on the circle and
$J^2=T_L$, as one sees from \eqref{eq:scaled}. Hence
\[
 f_t=T_{t-1}J,\qquad
 J f_t^{-1}J^{-1}=T_{1-t}J^{-1}=T_{-L}f_{2-t}.
\]
Conjugacy by a degree-one lift changes the displacement of iterates
by a bounded amount. Inversion reverses the sign of the translation
number. It follows that
\begin{equation}\label{eq:reflect}
 R(2-t)=1-R(t),\qquad R(1)=1/2 .
\end{equation}

\begin{lemma}[Two extra iterates per turn]\label{lem:turn}
For $t\ge0$, put $\theta(t)=t/(a+t)$. Then
\begin{equation}\label{eq:turn}
 R(\theta(t))=\frac{R(t)}{1+2R(t)} .
\end{equation}
\end{lemma}
\begin{proof}
Let $s=\theta(t)$, $\lambda=1-s$ and $E(u)=s+\lambda u$.
The identities $E(1)=1$ and $\lambda t=as$ give
\begin{equation}\label{eq:first}
 f_s(E(u))=E(f_t(u))\quad(0\le u\le L),\qquad E(L)=L-as .
\end{equation}
Indeed, $E$ preserves the side of the break at $1$, so the two
affine functions of $u$ on each side have the same slope and agree
at $1$.

The image $E([0,L])$ is $[s,L-as]$. When $f_t(u)$
passes $L$, we must account for the part of the circle outside
this image. For $0\le v\le t$ we have
\[
 1\le E(L+v)=L-as+\lambda v\le L .
\]
The contracting branch followed by the expanding branch gives
\begin{equation}\label{eq:second}
 f_s(E(L+v))=L+\lambda v/a,\qquad
 f_s^2(E(L+v))=L+E(v).
\end{equation}
The second equality uses $\lambda v/a\le s<1$.

For $0\le u<L$, write $f_t(u)=mL+u'$ with $0\le u'<L$.
Here $m\ge0$ and, if $m\ge1$, then $(m-1)L+u'\le t$ because
$f_t(u)\le L+t$. Thus \eqref{eq:second} can be applied successively
with $v=(m-1)L+u',\ldots,u'$, using periodicity after each pair
of steps. Together with \eqref{eq:first} this gives
\[
 f_s^{1+2m}(E(u))=mL+E(u').
\]
This includes the case of several turns in a single iterate.

Write $f_t^j(u)=M_jL+u_j$ with $0\le u_j<L$. Concatenating the
preceding orbit segments yields
\[
 f_s^{j+2M_j}(E(u))=M_jL+E(u_j).
\]
Now $M_j/j\to R(t)$, and the points $E(u_j)$ stay in a bounded
interval. Taking the average in turns along these times gives
\[
 R(s)=\lim_{j\to\infty}\frac{M_j}{j+2M_j}
     =\frac{R(t)}{1+2R(t)} .
\]
\end{proof}

For instance, the interval $[2,L]$ of level $1$ maps under $\theta$
to the interval of level $1/3$. For level $2/5$ the starting interval
is $[L+2,2L]$ of level $2$. The function $r\mapsto r/(1+2r)$ is
strictly increasing on $[0,\infty)$, and $\theta$ maps that half-line
onto $[0,1)$. Equations \eqref{eq:reflect} and \eqref{eq:turn}
therefore identify the full intervals. Dividing their endpoints by
$L$ recovers \eqref{eq:examples}.

\subsection{Removing the intervals of locking}
Let $P=[0,2]$. Split the nonnegative half-line at $nL$ and $nL+2$
for $n=0,1,\ldots$. On $[nL+2,(n+1)L]$ the value of $R$ is $n+1$.
The other pieces are translates of $P$. Applying $\theta$ and
using reflection gives, for $n\ge0$, the maps
\begin{equation}\label{eq:maps}
 B_{n,+}(x)=\theta(nL+x),\qquad
 B_{n,-}(x)=2-\theta(nL+x).
\end{equation}
Their images are pairwise disjoint closed intervals. Between
successive images in $[0,1)$ are the open gaps
\[
 G_n=(\theta(nL+2),\theta((n+1)L)).
\]
In $(1,2]$ the gaps are $2-G_n=\{2-x:x\in G_n\}$. The interval
images and these gaps cover $P$ except for the point $1$.

By Lemma~\ref{lem:turn}, $R$ equals $(n+1)/(2n+3)$ on $G_n$.
Moreover,
\begin{equation}\label{eq:carry}
 R(B_{n,+}(x))=\frac{n+R(x)}{1+2(n+R(x))},\qquad
 R(B_{n,-}(x))=1-R(B_{n,+}(x)).
\end{equation}
Thus any finite composition of the maps in \eqref{eq:maps} takes
each gap to an open interval of constant rational rotation number.
We estimate how much length these intervals remove.

\begin{lemma}\label{lem:dist}
For any finite composition $W$ of the maps in \eqref{eq:maps} and
any interval $J_0\subset P$,
\begin{equation}\label{eq:dist}
 \frac{|W(J_0)|}{|W(P)|}\ \ge\
 \frac{|J_0|}{2D},\qquad D=\exp\!\left(\frac{4}{a-1}\right).
\end{equation}
\end{lemma}
\begin{proof}
Each branch $B=B_{n,\pm}$ satisfies
\[
 |B'(x)|=\frac{a}{(a+nL+x)^2}\le\frac1a,\qquad
 \left|\frac{d}{dx}\log|B'(x)|\right|\le\frac2a .
\]
For a composition of $k$ branches, apply the chain rule to
$\log|W'|$. In the term with $j$ branches to its right the two
arguments differ by at most $a^{-j}|x-y|$. Hence for $x,y\in P$,
\[
 \left|\log|W'(x)|-\log|W'(y)|\right|
 \le \frac2a |x-y|\sum_{j=0}^{k-1}a^{-j}
 \le \frac{4}{a-1}.
\]
The ratio of the largest to the smallest absolute derivative is at
most $D$. Integration over $J_0$ and $P$ gives \eqref{eq:dist}.
\end{proof}

\begin{proof}[Proof of Theorem~\ref{thm:complete}]
Let $P_k$ be the union of $W(P)$ over all words of length $k$,
with $P_0=P$ for the empty word. At each fixed depth these intervals
are pairwise disjoint. Since $L>2$, the gap $G_0$ has positive
length. In passing from $W(P)$ to its children $W(B_{n,\pm}(P))$
we remove at least $W(G_0)$. Lemma~\ref{lem:dist} gives a uniform
lower bound $\eta=|G_0|/(2D)>0$ on the fraction removed.
Countable additivity now gives
\[
 |P_{k+1}|\le(1-\eta)|P_k|,\qquad |P_k|\le 2(1-\eta)^k .
\]
In particular $\bigcap_{k\ge0}P_k$ is null. A point leaving the
nested sets belongs to an image of a gap or is of the form $W(1)$.
The latter points are countable. By \eqref{eq:carry}, every image
of a gap lies in the interior of a rational level.

The remaining part of the period $[0,L]$ is covered by
\eqref{eq:integer} up to endpoints. Returning to $\mu=t/L$ proves
the full-measure assertion. Translation by one shifts the level by
one, so the terms of \eqref{eq:series} count each interval once
on the parameter circle, including the integer plateau. Distinct
levels are disjoint, and even denominators contribute zero. Finally,
a nontrivial interval at an irrational level would be disjoint from
a set of full measure. Existence of the level follows from continuity
and the unit shift of $\tau_a$.
\end{proof}

\section{Exact computations for slopes 2 and 1/2}\label{sec:checks}

For a denominator cutoff $Q$ let
\[
 S_Q=\sum_{q=1}^Q\ \sum_{\substack{0\le p<q\\ \gcd(p,q)=1}}\ell_{p/q}.
\]
We include $I_0=[-1/3,0]$ once, or equivalently its translate
$[2/3,1]$. Table~\ref{tab:sum} shows how much of a period is accounted
for by small denominators.

\begin{table}[htb]
\centering
\caption{Cumulative lengths at $a=2$. The second column counts all
reduced levels through denominator $Q$, including $0/1$. The third
counts those of positive width.}\label{tab:sum}
\begin{tabular}{rrrrr}
\toprule
$Q$ & Levels & Intervals & $S_Q$ & $1-S_Q$\\
\midrule
 10 &    32 &   19 & 0.493514466 & 0.506485534\\
 20 &   128 &   83 & 0.558195565 & 0.441804435\\
 50 &   774 &  511 & 0.626586952 & 0.373413048\\
100 &  3044 & 2007 & 0.671186990 & 0.328813010\\
150 &  6858 & 4551 & 0.695366182 & 0.304633818\\
200 & 12232 & 8151 & 0.711478101 & 0.288521899\\
\bottomrule
\end{tabular}
\end{table}

\subsection*{Computational method}
For each level we used \eqref{eq:rec}--\eqref{eq:answer} with rational
arithmetic. A second calculation iterated \eqref{eq:scaled} at each
endpoint, choosing the branch from the current coordinate at every
step. This checked all $24\,464$ return equations independently of
the predicted ranks. To round the sum, we replaced each positive
width $w$ by $\lfloor 10^{25}w\rfloor/10^{25}$. Adding $10^{-25}$
per positive term gives an upper bound. The two bounds round to the
same nine decimal places in each row.

The $8\,151$ plateaus in the last row still leave nearly $29\%$
of the period unaccounted for. By Theorem~\ref{thm:complete} all of
this remaining length is recovered by summing the widths at larger
denominators.

\smallskip

\section*{Declarations}
\noindent\textbf{Funding.} This research received no specific grant.\\[3pt]
\textbf{Competing interests.} The authors declare no competing interests.\\[3pt]
\textbf{Data and code availability.} The supplement contains
\texttt{locking\_intervals.py} and the exact endpoints for $a=2$,
$q\le200$ in \texttt{intervals.csv}.\\[3pt]
\textbf{AI use.} The authors take full responsibility for the work,
including the material prepared with AI assistance described in
Section~\ref{sec:checks}.

\end{document}